\documentclass[11pt,reqno]{amsart}
\usepackage{graphicx}
\usepackage{amsmath,amssymb,amsthm}
\usepackage[mathlines]{lineno}
\usepackage{hyperref}
\usepackage{mathtools}
\usepackage{enumitem}
\usepackage{xcolor}
\usepackage[margin=1in]{geometry}

\theoremstyle{plain}
\newtheorem{theorem}{Theorem}[section]

\newtheorem{lemma}[theorem]{Lemma}
\newtheorem{corollary}[theorem]{Corollary}
\newtheorem{definition}[theorem]{Definition}

\newtheorem{proposition}[theorem]{Proposition}

\newcommand{\ex}{\operatorname{ex}}

\begin{document}

\title{The codegree Tur\'an density of the $3$-uniform tight cycles $C_5$ and $C_7$}
\begin{abstract}
Let $C_\ell$ denote the $3$-uniform tight cycle of length $\ell$.
We prove that, for every $\varepsilon>0$, every sufficiently large
$n$-vertex $3$-uniform hypergraph with minimum codegree at least
$(1/3+\varepsilon)n$ contains both $C_5$ and $C_7$.
This shows that the codegree Tur\'an densities of $C_5$ and $C_7$ are both $1/3$.
\end{abstract}

\author{Hanle Dai}
\address{School of Mathematical Sciences, Beijing University of Posts and Telecommunications, Beijing, China}
\email{hanledai@bupt.edu.cn}

\author{Luyining Gan}
\address{School of Mathematical Sciences, Beijing University of Posts and Telecommunications, Beijing, China; Key Laboratory of Mathematics and Information Networks (BUPT), Ministry of Education, China}
\email{elainegan@bupt.edu.cn}
\thanks{L. Gan was partially supported by the National Natural Science Foundation of China (12401446) and the Fundamental Research Funds for the Central Universities.}

\author{Jie Han}
\address{School of Mathematics and Statistics, Beijing Institute of Technology, Beijing, China}
\email{han.jie@bit.edu.cn}
\thanks{J. Han was partially supported by the National Natural Science Foundation of China (12371341) and the Fundamental Research Funds for the Central Universities.}

\author{Jie Hu}
\address{School of Mathematical Sciences and LPMC\\ Nankai University\\ Tianjin\\ China}
\email{hujie@nankai.edu.cn}
\thanks{J. Hu was partially supported by the National Natural Science Foundation of China (12301443) and the Fundamental Research Funds for the Central Universities.}

\maketitle

\section{Introduction}

How large can the minimum codegree of a $3$-uniform hypergraph be if it contains
no tight cycle of a given length? This is the minimum codegree version
of the classical Tur\'an problem, which asks for the maximum number
of edges in a hypergraph avoiding a fixed subgraph
\cite{Turan1941,Keevash2011}. 
A \emph{$3$-uniform hypergraph} ($3$-graph for short) $H$ consists of a
vertex set $V(H)$ and an edge set $E(H)\subseteq\binom{V(H)}{3}$.
The neighborhood of a vertex pair $(x,y)$ is
$N_H(x,y)=\{z\in V(H):\{x,y,z\}\in E(H)\}$, and its
\emph{codegree} is $d_H(x,y)=|N_H(x,y)|$. Write $\delta_2(H)$ for
the minimum of $d_H(x,y)$ over all vertex pairs.
A $3$-graph is \emph{$F$-free} if it contains no copy of $F$ as a
subgraph. For a fixed $3$-graph $F$, its \emph{codegree Tur\'an number} is defined by
\[
  \ex_2(n,F)=\max\{\delta_2(H): |V(H)|=n,\ H\text{ is }F\text{-free}\},\]
and its \emph{codegree Tur\'an density} is
\[
  \gamma(F)=\lim_{n\to\infty}\frac{\ex_2(n,F)}{n}.
\]
This limit exists by a result of Mubayi and Zhao
\cite[Proposition~1.2]{MubayiZhao2007}.

For $\ell\ge4$, the \emph{tight cycle} $C_\ell$ has vertices
$v_1,\ldots,v_\ell$ in cyclic order, with an edge on each three
consecutive vertices. The case $\ell=4$ is the tetrahedron
$K_4^{(3)}$, for which Czygrinow and Nagle~\cite{CzygrinowNagle2001}
conjectured that $\gamma(C_4)=1/2$. For $\ell\ge5$, the answer
depends on the residue of $\ell$ modulo three. When $3\mid\ell$,
the indices modulo three give a tripartition of $C_\ell$.
Erd\H{o}s's theorem on complete partite hypergraphs~\cite{Erdos1964}
then implies that every $C_\ell$-free $3$-graph on $n$ vertices has
$o(n^3)$ edges, and hence $\gamma(C_\ell)=0$.

Han, Lo and Sanhueza-Matamala~\cite[Section~10]{HLS} partitioned
$3m$ vertices into three equal classes labelled $0,1,2$ and took as
edges precisely those triples whose labels sum to $1$ modulo three.
For $3\nmid\ell$, this gives a $C_\ell$-free $3$-graph of minimum
codegree $m-1$ and hence the lower bound $\gamma(C_\ell)\ge1/3$,
which they conjectured to be sharp for every such $\ell\ge5$.


The dependence on the cycle length also appears in higher uniformity.
For fixed $k\ge3$ and sufficiently large $\ell$, the codegree Tur\'an
density of the $k$-uniform tight cycle of length $\ell$ is $1/2$ if
$k/\gcd(k,\ell)$ is even~\cite{HLS}, and is at most $1/3$ if this
quotient is odd~\cite{MaRong,BaloghLuoSankar}. For prime $k\ge3$ and
sufficiently large $\ell$ with $k\nmid\ell$, Ma and Rong~\cite{MaRong}
proved that the density is $1/3$.
Recent work also treats proper subgraphs of cycles~\cite{PigaSalesSchulke,DingLayeredCycles,LinZhouVanishing}, ordinary Tur\'an densities of cycles~\cite{KamcevLetzterPokrovskiy,BodnarShortCycles,GrahamC5}, the uniform Tur\'an density~\cite{BucicUniform} and the codegree-squared densities~\cite{DvorakSquared}.



\subsection{Main results}

Piga, Sanhueza-Matamala and Schacht~\cite{PigaSanhuezaSchacht2026}
proved the conjecture of Han, Lo and Sanhueza-Matamala for
$\ell=10,13,16$ and for all $\ell\ge19$
with $3\nmid\ell$. Ma~\cite{MaC11} proved it for $\ell=11,14,17$.
This left open the cases $\ell = 5,7,8$ for the conjecture of~\cite{HLS}. For the first two, the upper
bounds obtained by flag algebras were $\gamma(C_5)\le0.3993$
\cite{BCL} and $\gamma(C_7)\le0.371$~\cite{BHLP}.
Our main results settle the remaining cases.

\begin{theorem}\label{thm:main-c5}
We have $\gamma(C_5)=1/3$ and consequently $\gamma(C_8)=1/3$.
\end{theorem}

\begin{theorem}\label{thm:main-c7}
We have $\gamma(C_7)=1/3$.
\end{theorem}

In particular, for every $\varepsilon>0$, every sufficiently large
$n$-vertex $3$-graph with minimum codegree at least
$(1/3+\varepsilon)n$ contains both $C_5$ and $C_7$.
As observed by Piga, Sanhueza-Matamala and
Schacht~\cite{PigaSanhuezaSchacht2026}, we have $\gamma(C_{\ell+3})\le\gamma(C_\ell)$ for every $\ell\ge4$.
Combining this inequality with Theorems~\ref{thm:main-c5}
and~\ref{thm:main-c7}, the lower bound in~\cite{HLS}
for $3\nmid\ell$, and the fact that $\gamma(C_\ell)=0$
for $3\mid\ell$ by Erd\H{o}s's theorem~\cite{Erdos1964},
we obtain the following corollary.

\begin{corollary}\label{cor:all-tight-cycles}
For every integer $\ell\ge5$, we have
\[
\gamma(C_\ell)=
\begin{cases}
0, & \text{if } 3\mid\ell,\\
1/3, & \text{otherwise}.
\end{cases}
\]
\end{corollary}

\subsection{Outline of the proof}

The proofs for $C_{10}$ and $C_{11}$ use overlapping copies of the
tetrahedron minus an edge to find a cyclic sequence of the prescribed
length in which vertices may repeat and every three consecutive terms form an edge
\cite{PigaSanhuezaSchacht2026,MaC11}. For $C_5$ and $C_7$ we work
with the possible completions of a pair to an edge. Suppose that
$\gamma(C_\ell)>1/3$ for $\ell\in\{5,7\}$, and fix
$1/3<d<\gamma(C_\ell)$. Pikhurko's extremal characterization
\cite[Theorem~8]{PikhurkoDegree} yields a $C_\ell$-free hypergraphon.
In Section~\ref{Sec:measurable} we obtain from it a binary function
$W$ such that almost every pair has completion probability at least
$d$, while a sample of $\ell$ vertices has probability zero of
containing the edges of $C_\ell$ in cyclic order. A rooted codegree
constraint also appears in the work of Falgas-Ravry, Pikhurko, Vaughan
and Volec~\cite{FPVVCodegree} on the tetrahedron minus an edge.

In Section~\ref{sec:finite-color-model} we extract a palette from $W$.
For each pair color and third class, it records which colors on the two
new pairs complete an edge. Pair colorings occur in
codegree constructions~\cite{FalgasRavry2013} and in Lamaison's
characterization of uniform Tur\'an density~\cite{LamaisonPalettes}.
Here we must also control pairs whose endpoints belong to the same
class. To do this we sample two representatives in the same dyadic
interval and use dyadic differentiation to preserve edge values under
substitution. Nearby representatives also occur in Petrov's work on
measurable hypergraphs~\cite{PetrovCorrection}.

Choose $0<\delta<d-1/3$ and put $D=d-\delta$. By Lemma~\ref{lem:palette-extraction}, every pair color has
completion proportion at least $D$ on average over the third
class, both within and across classes. Moreover,
the palette must reject at least one edge of every compatible
configuration of $C_\ell$, since otherwise the same lemma would give
$t(C_\ell,W)>0$. For a fixed pair color within one class, the possible
completions in a second class form the arcs of a digraph on the colors.

In Section~\ref{sec:C5}, we prove the upper bound for
$C_5$ by averaging the completion proportions over a maximum clique
in an auxiliary graph on the colors. In Section~\ref{sec:C7},
we treat $C_7$ by selecting one color for each ordered pair of classes
whose digraph has positive arc density. We weight the completion bounds
for the selected colors by the corresponding arc densities and sum
over ordered triples of classes. The cubic terms cancel in this sum.
Both arguments yield $3D\le1$, contrary to $D>1/3$.





\section{A hypergraphon reduction}\label{Sec:measurable}
Write $[n]=\{1,\ldots,n\}$ and let $\binom{X}{r}$ denote the family
of $r$-element subsets of a finite set $X$. We write $xy$ for the
unordered pair $\{x,y\}$ and $xyz$ for the triple $\{x,y,z\}$.
All integrals are taken with respect to Lebesgue measure.

To describe both pair codegrees and tight cycle densities, we assign one
coordinate to each vertex and one to each unordered pair. Following
Zhao~\cite[Section~1.1]{ZhaoHypergraphLimits}, write $r_{<}(A)$ for
the family of nonempty proper subsets of a finite set $A$. Write
$x_i$ for $x_{\{i\}}$ and $x_{ij}$ for $x_{\{i,j\}}$, so $x_{ij}=x_{ji}$.
For a triple $e=\{i,j,k\}$ with $i<j<k$, the subvector indexed by
$r_{<}(e)$ is $\mathbf x_{r_{<}(e)}=(x_i,x_j,x_k,x_{ij},x_{ik},x_{jk})$.
For instance, the consecutive edges $123$ and $234$ of a tight cycle
share the coordinates $x_2,x_3,x_{23}$.

\begin{definition}[$3$-hypergraphon]
A \emph{$3$-hypergraphon} is a measurable function
$W:[0,1]^{r_{<}([3])}\to[0,1]$ invariant under every permutation
of $[3]$ acting simultaneously on the three vertex coordinates and
the three pair coordinates.
\end{definition}

Let $F$ be a $3$-graph on $[h]$, and let $r([h],2)$ denote the
family of singletons and unordered pairs in $[h]$. Give each
$S\in r([h],2)$ an independent uniform coordinate $x_S\in[0,1]$.
The \emph{homomorphism density} of $F$ in a $3$-hypergraphon $W$ is
\[
  t(F,W)=\int_{[0,1]^{r([h],2)}}
         \prod_{e\in E(F)} W(\mathbf x_{r_{<}(e)})\,d\mathbf x ,
\]
where $d\mathbf x$ is product Lebesgue measure on all $h+\binom h2$
coordinates. Conditional on these coordinates, include each triple
$e$ independently with probability $W(\mathbf x_{r_{<}(e)})$. Then
$t(F,W)$ is the probability that all edges of $F$ are present.
We call $W$ \emph{$F$-free} if $t(F,W)=0$.

Following Pikhurko~\cite[Section~3, equation~(9)]{PikhurkoDegree},
we compute the codegree of the pair $ij$ by fixing $x_i,x_j,x_{ij}$. For almost every $(x_i,x_j,x_{ij})\in[0,1]^3$, a new vertex $k$ completes $ij$ to an edge with probability
\[
  q_W(x_i,x_j,x_{ij})
  =\int_{[0,1]^3} W(x_i,x_j,x_k,x_{ij},x_{ik},x_{jk})
                    \,dx_k\,dx_{ik}\,dx_{jk}.
\]
The \emph{minimum codegree} of $W$ is
\[
  \delta_2(W):=\operatorname*{ess\,inf}_{(x,y,s)\in[0,1]^3} q_W(x,y,s).
\]
Equivalently, $\delta_2(W)$ is the largest $d$ such that
$q_W(x,y,s)\ge d$ for almost every $(x,y,s)\in[0,1]^3$.

For the application of Lemma~\ref{lem:palette-extraction},
we require a $\{0,1\}$-valued Borel $3$-hypergraphon.
\begin{proposition}\label{prop:cycle-kernels}
For every $\ell\ge5$, there is a $C_\ell$-free $\{0,1\}$-valued Borel $3$-hypergraphon
$W$ such that $q_W\ge\gamma(C_\ell)$
almost everywhere.
\end{proposition}

\begin{proof}
By Pikhurko~\cite[Theorem~8]{PikhurkoDegree}, the maximum of $\delta_2(U)$
over all $C_\ell$-free $3$-hypergraphons $U$ is $\gamma(C_\ell)$.
Fix a hypergraphon $U$ attaining this maximum.
Averaging a Borel version of $U$~\cite[Lemma~1.25]{Kallenberg2002}
over the six vertex permutations gives a symmetric Borel function
equal to $U$ almost everywhere. By Fubini's theorem, we can use this
representative without changing $t(C_\ell,U)$ or $\delta_2(U)$.

Set $W=\mathbf{1}_{\{U>0\}}$. Since $W\ge U$, we have
$q_W\ge q_U\ge\gamma(C_\ell)$ almost everywhere. The integrands
defining $t(C_\ell,W)$ and $t(C_\ell,U)$ vanish on exactly the same
set, so $t(C_\ell,W)=0$.
\end{proof}

\section{Palettes}\label{sec:finite-color-model}

In Section~\ref{Sec:measurable}, $q_W$ gives the probability that a third vertex completes a fixed pair to an edge. 
Here we use a finite color model, called a \emph{palette}, to count the admissible colorings of the two new pairs formed with the third vertex. 
We must also determine which edges allowed by the palette can occur together in $W$.

Let $m,M$ be positive integers. A \emph{palette} on the class set
$[m]$ is a pair $\mathcal P=([M],\mathcal A)$, where $[M]$ is the
color set and $\mathcal A$ assigns to each $i,j,k\in[m]$ with
$k\notin\{i,j\}$ a set $\mathcal A_{ijk}\subseteq[M]^3$ of
\emph{admissible ordered triples} of colors.
For distinct $i,j,k$, the coordinates of $\mathcal A_{ijk}$ correspond
to the pairs $ij,ik,jk$, in this order. We require that all six
orderings of the classes give the same set of colorings of these
pairs. For $i=j$, we require $r\ne t$ whenever
$(s,r,t)\in\mathcal A_{iik}$.

A \emph{configuration} of a $3$-graph $F$ consists of a partition
$V(F)=V_1\cup\cdots\cup V_m$ into possibly empty classes, a linear
order on each class, and a coloring $\varphi:\binom{V(F)}2\to[M]$.
We specify the order within each class by listing its vertices from first to last. Let $u\in V_i$, $v\in V_j$ and $w\in V_k$, where $k\notin\{i,j\}$.
If $i=j$, assume that $(u,v)$ respects the prescribed order within class $i$.
Given a configuration, the palette $\mathcal P$
\emph{accepts} precisely those triples $uvw$ of this form for which
\[
  \bigl(\varphi(uv),\varphi(uw),\varphi(vw)\bigr)\in\mathcal A_{ijk}.
\]

A configuration is \emph{compatible} if the class orders extend
to an order $\prec$ on $V(F)$ in which the first vertex of every
edge meeting exactly two classes belongs to the repeated class. 
We say that $F$ \emph{admits} $\mathcal P$ if $\mathcal P$ accepts every edge for some compatible
configuration of $F$.

For $k\notin\{i,j\}$ and $s\in[M]$, write
\[
  P_{ijk}(s)=\{(r,t)\in[M]^2:(s,r,t)\in\mathcal A_{ijk}\}.
\]
For $u\in V_i$, $v\in V_j$ and $w\in V_k$ as above, fixing the color
of $uv$ to be $s$ leaves $|P_{ijk}(s)|$ choices for the colors of
$uw$ and $vw$ that make $uvw$ an accepted triple.

\begin{lemma}[Palette extraction]\label{lem:palette-extraction}
Let $W:[0,1]^6\to\{0,1\}$ be a Borel $3$-hypergraphon with $q_W\ge d$
almost everywhere, where $0<d\le1$. Fix $0<\delta<d$ and set $D=d-\delta$.
For every integer $M>4/\delta$ and all sufficiently large integers $m$,
there is a palette $\mathcal P$ with $m$ classes and $M$ colors
satisfying the following properties.
\begin{enumerate}[label=\textup{(\roman*)},leftmargin=*]
\item For any two distinct classes $i,j$ and every color $s\in[M]$,
\begin{equation}\label{eq:palette-cross}
  \frac{1}{mM^2}\sum_{k\notin\{i,j\}} |P_{ijk}(s)|\ge D.
\end{equation}
\item For every class $i$ and every color $s\in[M]$,
\begin{equation}\label{eq:palette-within}
  \frac{1}{mM^2}\sum_{k\ne i} |P_{iik}(s)|\ge D.
\end{equation}
\item If a finite $3$-graph $F$ admits $\mathcal P$, then $t(F,W)>0$.
\end{enumerate}
\end{lemma}

Fix $W,d,\delta,D,M$ as in Lemma~\ref{lem:palette-extraction}.
For positive integers $m$ and $T$, we construct $T$ random palettes
on $m$ classes. We work on a common probability space
$(\Omega,\mathcal F,\mathbb P)$ and use capital letters for random
coordinates and lower-case letters for their realizations.

All trials share the mutually independent random variables
\[
  X_i \quad (i\in[m]), \qquad
  X_{ij}(s) \quad (1\le i\le j\le m,\ s\in[M]).
\]
Each is uniformly distributed on $[0,1]$. Here $X_i$ is the vertex
coordinate of class $i$, and $X_{ij}(s)$ is the coordinate of a pair
of color $s$ in classes $i,j$.
We set $X_{ji}(s)=X_{ij}(s)$ and write $\mathbf S_0$ for the vector
of the shared variables.

For two vertices in class $i$, using $X_i$ twice would put the pair
on the diagonal, where the bound on $q_W$ need not hold. In trial $n$
we therefore sample a second vertex coordinate $Y_i^{(n)}$ near $X_i$.
We want to replace $X_i$ by $Y_i^{(n)}$ without changing the value of
$W$, even when the other vertex coordinates come from earlier trials.

For $x\in[0,1]$ and a nonnegative integer $L$, let $I_L(x)$ be the
interval containing $x$ in the dyadic partition of $[0,1]$ into
$2^L$ intervals of length $2^{-L}$. Fix nonnegative integers
$L_1,\ldots,L_T$, one for each trial. Conditional on $\mathbf S_0$,
the variables $Y_i^{(n)}$ are independent over all $i\in[m]$ and
$n\in[T]$, with
\[
  Y_i^{(n)}\mid\mathbf S_0
  \sim \operatorname{Unif}\bigl(I_{L_n}(X_i)\bigr).
\]
Thus $|Y_i^{(n)}-X_i|\le 2^{-L_n}$ almost surely. For $n\in[T]$,
let $\mathbf S_n$ consist of $\mathbf S_0$ and all $Y_i^{(a)}$ with
$a\le n$. Since $\mathbf S_0$ has a density and the additional
coordinates have a joint conditional density, $\mathbf S_n$ has a
joint density. In particular, its coordinates are almost surely
distinct.

Write $\mathcal P_n=([M],\mathcal A^{(n)})$ for the random palette
in trial $n$. For $i,j,k\in[m]$ with $k\notin\{i,j\}$ and colors
$s,r,t\in[M]$, define the random vector $\mathbf X:\Omega\to[0,1]^6$
by
\[
  \mathbf X=\bigl(Z,X_j,X_k,X_{ij}(s),X_{ik}(r),X_{jk}(t)\bigr),
  \qquad
  Z=\begin{cases}
      X_i,& i\ne j,\\
      Y_i^{(n)},& i=j.
    \end{cases}
\]
The entries correspond, in order, to $u,v,w,uv,uw,vw$, where
$u,v,w$ lie in classes $i,j,k$, respectively. If $i=j$, take $(u,v)$
in their class order and exclude all triples $(s,r,r)$. For each
remaining triple, $W(\mathbf X)$ is the indicator of admissibility.
In other words, for each remaining triple $(s,r,t)$ and for each outcome $\omega\in\Omega$,
\[
  (s,r,t)\in\mathcal A_{ijk}^{(n)}(\omega)
  \quad\Longleftrightarrow\quad W\bigl(\mathbf X(\omega)\bigr)=1.
\]

\begin{lemma}[Completion bounds]\label{lem:palette-completions}

For fixed $M$ and all sufficiently large $m$, the palette in
any trial satisfies both \eqref{eq:palette-cross} and
\eqref{eq:palette-within} with high probability.

\end{lemma}

\begin{proof}
Fix $n,i,j,s$ and condition on the random vector
$\mathbf Z=(Z,X_j,X_{ij}(s))$ of pair coordinates. For each third
class $k\notin\{i,j\}$, let $B_k=|P_{ijk}^{(n)}(s)|/M^2$, where
$P_{ijk}^{(n)}(s)$ is the completion set in $\mathcal P_n$.
Put $B_k=0$ for $k\in\{i,j\}$. Given $\mathbf Z$, the random
variables $B_k$ are independent, since distinct third classes use
disjoint sets of additional variables.

For $k\notin\{i,j\}$ and $r\ne t$, the variables
$X_k,X_{ik}(r),X_{jk}(t)$ are independent and uniform on $[0,1]$
and are independent of $\mathbf Z$. Hence
\[
  \mathbb P\bigl((s,r,t)\in\mathcal A_{ijk}^{(n)}\mid\mathbf Z\bigr)
  =q_W(\mathbf Z).
\]
There are at least $m-2$ such classes and $M(M-1)$ such color pairs.
Since $\mathbf Z$ has a density, $q_W(\mathbf Z)\ge d$ almost surely.
Consequently, for $m>8/\delta$ and $M>4/\delta$, almost surely
\[
  \mathbb E\left[\frac1m\sum_k B_k\,\middle|\,\mathbf Z\right]
  \ge \left(1-\frac2m\right)\left(1-\frac1M\right)q_W(\mathbf Z)
  \ge d-\frac2m-\frac1M>D+\frac\delta2.
\]
Applying Hoeffding's inequality~\cite[Theorem~2]{H63} conditionally and taking a union
bound over $i,j,s$, we obtain a failure probability of at most
$m^2M e^{-m\delta^2/2}=o(1)$ with $M$ fixed.
\end{proof}

In trial $n$, consider an ordered six-tuple consisting of three
distinct vertex variables from $\mathbf S_{n-1}$ followed by three
distinct pair variables from $\mathbf S_0$. A \emph{replacement} $R$
substitutes $Y_i^{(n)}$ for one of the original vertex variables
$X_i$ in this tuple, leaving the other five coordinates fixed. Write $\mathbf X_R$ and $\mathbf X'_R$
for the $[0,1]^6$-valued random vectors before and after the replacement.
The set $\mathcal R_n$ of possible replacements is determined by the
indices of the variables and is therefore fixed before sampling.

\begin{lemma}[Vertex replacement]\label{lem:vertex-replacement}
Fix $n\in[T]$ and $L_1,\ldots,L_{n-1}$. Then
\[
  \lim_{L_n\to\infty}
  \mathbb P\bigl(W(\mathbf X_R)=W(\mathbf X'_R)
  \text{ for all }R\in\mathcal R_n\bigr)=1.
\]
\end{lemma}

\begin{proof}
For each $R\in\mathcal R_n$, let $E_R$ denote the event that $R$
changes the value of $W$. Its conditional probability
$Q_R=\mathbb P(E_R\mid\mathbf S_{n-1})$ is a random variable taking
values in $[0,1]$.

Suppose $R$ replaces $X_i$. Given $\mathbf S_{n-1}(\omega)$, write
$x_i=X_i(\omega)$. Let $g:[0,1]\to\{0,1\}$ be the function obtained
by fixing the other five coordinates at their values in $\mathbf X_R(\omega)$.
The conditional law of $Y_i^{(n)}$ is uniform on $I_{L_n}(x_i)$.
Since $\mathbf X_R$ has a joint density, dyadic differentiation and
Fubini's theorem give
\[
  Q_R(\omega)=\frac{1}{|I_{L_n}(x_i)|}
  \int_{I_{L_n}(x_i)} |g(t)-g(x_i)|\,dt
  \longrightarrow 0 \qquad\text{for almost every }\omega
  \text{ as } L_n\to\infty.
\]
As $0\le Q_R\le1$, bounded convergence yields
$
  \mathbb P(E_R)=\mathbb E[Q_R]
  \longrightarrow 0 \qquad\text{as } L_n\to\infty.
$
Since the number of possible replacements depends only
on $m$, $M$ and $n$, the union bound gives
\[
  1\ge \mathbb P\!\left(\bigcap_{R\in\mathcal R_n}E_R^{\,c}\right)
  \ge 1-\sum_{R\in\mathcal R_n}\mathbb P(E_R)
  \longrightarrow 1 \qquad\text{as } L_n\to\infty. \qedhere
\]
\end{proof}

By Lemma~\ref{lem:vertex-replacement}, once $L_1,\ldots,L_{n-1}$ are fixed, we can make the probability of any failed replacement in trial $n$ arbitrarily small by taking $L_n$ sufficiently large. 
The use of nearby representatives in Lemma~\ref{lem:vertex-replacement}
is related to the approach of Petrov~\cite{PetrovCorrection}.
Our proof in the following lemma is inspired by similar proofs in~\cite[Section~3.2]{ElekSzegedy2012} and~\cite{PetrovCorrection}.


\begin{lemma}[Positive density]\label{lem:sample-positive-density}
Almost surely, for every finite $3$-graph $F$ and every assignment
$\mathbf X=(X_S)_{S\in r(V(F),2)}$ of variables of the corresponding
types from $\mathbf S_T$ with six distinct variables on each edge,
if $W(\mathbf X_{r_{<}(e)})=1$ for every $e\in E(F)$,
then $t(F,W)>0$.
\end{lemma}

\begin{proof}
Put $A=\{\mathbf x\in[0,1]^6:W(\mathbf x)=1\}$. By dyadic
differentiation, almost every point of $A$ is a dyadic density point
of $A$. Each vector of six distinct coordinates of $\mathbf S_T$
has a joint density, and there are only finitely many such vectors.
Hence, almost surely, every sampled six-tuple of distinct coordinates
that lies in $A$ is a dyadic density point of $A$.

Fix a realization with this property. For an assignment as in the
lemma, let $z_S$ be the value assigned to each vertex or pair $S$
of $F$. For each $L$, sample a new vector $\mathbf U=(U_S)_S$ with
independent coordinates, each $U_S$ uniform on $I_L(z_S)$. Distinct
sets $S$ receive independent coordinates even when their assigned
values coincide. 
For every edge $e$, the random vector $\mathbf U_{r_{<}(e)}$ is
uniform in the corresponding dyadic box.
The density point property gives
$
  \lim_{L\to\infty}\mathbb P\bigl(W(\mathbf U_{r_{<}(e)})=1\bigr)=1.
$
Since $F$ has finitely many edges, the same holds for all edges
simultaneously. Thus the product defining $t(F,W)$ equals $1$ on
a set of positive measure.
\end{proof}

\begin{proof}[Proof of Lemma~\ref{lem:palette-extraction}]

Fix $m$ sufficiently large such that
$m^2M\exp(-m\delta^2/2)<1/4$,
and let $K$ be the number of palettes with $m$ classes and $M$ colors.
For an integer $h\ge3$, take $T=2hK$ trials.
By Lemma~\ref{lem:vertex-replacement}, choose $L_1,\ldots,L_T$
successively so that, for each $n\in[T]$, the probability that
some replacement in $\mathcal R_n$ changes the value of $W$
is less than $1/4$.

Call trial $n$ \emph{good} if $\mathcal P_n$ satisfies both \eqref{eq:palette-cross} and
\eqref{eq:palette-within}, and if every replacement in $\mathcal R_n$ preserves the value
of $W$. Let $N$ count the good trials. By the union bound, each
trial is good with probability greater than $1/2$, and hence
\[
  \mathbb E[N]=\sum_{n=1}^T\mathbb P(\text{trial }n\text{ is good})
  >T/2=hK.
\]

For sufficiently large $m$,
let $K$ be the number of palettes with $m$ classes and $M$ colors.
For an integer $h\ge3$, take $T=2hK$ trials. 
By Lemma~\ref{lem:vertex-replacement}, choose $L_1,\ldots,L_T$ successively so that, for each $n$, all replacements in trial $n$ preserve the value of $W$ with high probability.

Call trial $n$ \emph{good} if $\mathcal P_n$ satisfies both completion
bounds and every replacement in $\mathcal R_n$ preserves the value
of $W$. Let $N$ count the good trials. By the union bound, each
trial is good with probability greater than $1/2$, so
\[
  \mathbb E[N]=\sum_{n=1}^T\mathbb P(\text{trial }n\text{ is good})
  >T/2=hK.
\]
Fix an outcome $\omega$ for which $N(\omega)\ge hK$, all sampled
coordinates are distinct and Lemma~\ref{lem:sample-positive-density}
holds. Such an outcome exists since the last two properties hold
almost surely. From now on, $x_i$, $x_{ij}(s)$ and $y_i^{(n)}$
denote the values of $X_i$, $X_{ij}(s)$ and $Y_i^{(n)}$ at this outcome.
By the pigeonhole principle, some palette $\mathcal P$ occurs as
$\mathcal P_n(\omega)$ in at least $h$ good trials.

Let $F$ be a $3$-graph on at most $h$ vertices admitting $\mathcal P$.
Choose a configuration accepted on every edge and a compatible order
$\prec$. Assign each vertex $u$ a distinct good trial $n(u)$ with
palette $\mathcal P$ so that $n(u)<n(v)$ whenever $u\prec v$.
Use the coordinates
\[
 z_u=y_i^{(n(u))}\quad(u\text{ in class }i),\qquad
 z_{uv}=x_{ij}(s)\quad(uv\text{ of color }s\text{ between classes }i,j).
\]
For $e=uvw$, put $\mathbf s_e=(z_{uv},z_{uw},z_{vw})$.
When $e$ meets two classes, list its repeated class first,
with $u\prec v$.
Since $e$ is accepted by $\mathcal P$, we have
\[
\begin{cases}
W(x_i,x_j,x_k,\mathbf s_e)=1,
& \text{classes }(i,j,k),\quad i,j,k\text{ distinct},\\
W(z_u,x_i,x_k,\mathbf s_e)=1,
& \text{classes }(i,i,k),\quad i\ne k.
\end{cases}
\]
In the second case, compatibility puts $u$ first in $e$,
so its trial already uses $z_u$.
Replace the remaining class points in increasing trial order.
At each step the points already substituted come from earlier
trials. The three pair points are distinct, since for a
two-class edge the two cross-pairs have different colors.
Thus each substitution is a replacement in a good trial
and preserves the value of $W$. Hence, we have
$
W(z_u,z_v,z_w,\mathbf s_e)=1.
$
Distinct vertices receive distinct points, so
Lemma~\ref{lem:sample-positive-density} gives $t(F,W)>0$.

One of the $K$ palettes occurs for arbitrarily large $h$. It satisfies
\textup{(i)} and \textup{(ii)}, and the preceding argument gives
\textup{(iii)} for every finite $F$.
\end{proof}

%

We now introduce some notation for the next two sections. Fix a palette $\mathcal P$ given by
Lemma~\ref{lem:palette-extraction} and a color $s\in[M]$.
For distinct classes $i,j$, let $D_{ij}$ be the digraph
on $[M]$ with arc set $P_{iij}(s)$ and put
$p_{ij}=|P_{iij}(s)|/M^2$.
Denote the outdegree and indegree of $c$ in $D_{ij}$
by $d_{ij}^+(c)$ and $d_{ij}^-(c)$, respectively, and let
$R_{ij}^{\pm}=\{c\in[M]:d_{ij}^{\pm}(c)>0\}$.
The first inequality below follows directly from
Lemma~\ref{lem:palette-extraction}\textup{(ii)}.
The second follows by averaging the first over $i$.

\begin{corollary}\label{lem:arc-density-bounds}
For every $s\in[M]$ and every $i\in[m]$, we have
\begin{equation}\label{eq:first-arc-bound}
   \frac1m\sum_{k\ne i}p_s^{ik}\ge D.
\end{equation}
Moreover, for every $s\in[M]$, there exists $i\in[m]$ such that
\begin{equation}\label{eq:second-arc-bound}
   \frac1m\sum_{k\ne i}p_s^{ki}\ge D.
\end{equation}
\end{corollary}

\par


\section{Codegree Tur\'an density of $C_5$}\label{sec:C5}

Suppose for a contradiction that $\gamma(C_5)>1/3$.
Choose $1/3<d<\gamma(C_5)$ and $0<\delta<d-1/3$ such that $D=d-\delta>1/3$.
By Proposition~\ref{prop:cycle-kernels}, there is a
$C_5$-free $\{0,1\}$-valued Borel $3$-hypergraphon $W$
with $q_W\ge d$ almost everywhere. Fix an integer $M>4/\delta$ and a sufficiently large
integer $m$, and take a palette $\mathcal P$ supplied by
Lemma~\ref{lem:palette-extraction}.

\subsection{Forbidden configurations}
Since $t(C_5,W)=0$, Lemma~\ref{lem:palette-extraction}\textup{(iii)}
implies that every compatible configuration of $C_5$ has at least
one edge rejected by $\mathcal P$.
Fix three pairwise distinct classes $i,j,k$.
We use the following three types of compatible configurations.
In each case, $u_1,\ldots,u_5$ are distinct vertices listed in
cyclic order. We specify each class order by listing the vertices
from first to last.
\begin{enumerate}[label=\textup{(\Roman*)},leftmargin=*,itemsep=3pt]
\item The class sequence is $(k,i,j,i,i)$, and
the order
within class $i$ is
either $(u_4,u_2,u_5)$ or $(u_5,u_2,u_4)$.
A compatible total order is
$u_4\prec u_2\prec u_5\prec u_3\prec u_1$ or
$u_5\prec u_2\prec u_4\prec u_3\prec u_1$, respectively.

\item The class sequence is $(k,k,i,j,i)$, with arbitrary
orders within the classes.
A compatible total order lists the vertices of class $k$ first,
then those of class $i$, and finally $u_4$, preserving the
given order within each class.

\item The class sequence is $(i,k,i,k,i)$, and the orders
within classes $i$ and $k$ are $(u_1,u_3,u_5)$ and $(u_2,u_4)$,
respectively.
A compatible total order is $u_1\prec u_2\prec u_3\prec u_4\prec u_5$.
\end{enumerate}
In each displayed total order, the first vertex of any edge meeting
two classes belongs to its repeated class. Thus, for every assignment
of pair colors, at least one of the five cyclic triples is rejected.

Fix a color $s\in[M]$ and a class $i\in[m]$. For each $k\ne i$, let
$R_{ik}^{\pm}=\{c\in[M]:d_{ik}^{\pm}(c)>0\}$ and
$A_k=R_{ik}^+\cup R_{ik}^-$.
Let $G_k$ be the simple graph on $R_{ik}^+\cap R_{ik}^-$
in which two colors are adjacent when at least one of the
two possible arcs between them belongs to $D_{ik}$.
If $G$ is a simple graph on at least one vertex
and $r=\omega(G)$ is its clique number, Tur\'an's theorem~\cite{Turan1941} gives
$2|E(G)|\le (1-1/r)|V(G)|^2$.

For $j\ne i$, $k\notin\{i,j\}$ and $a\in[M]$, define
$N_k(a)=\{x\in[M]:(x,y)\in P_{ijk}(a)
\text{ for some }y\in[M]\}$ and
$c_k(a)=|P_{ijk}(a)|/M^2$.
Let $B_k^-$ and $B_k^+$ be the sets of colors outside $A_k$
with positive indegree and outdegree in $D_{ki}$, respectively.
Configurations \textup{(I)}--\textup{(III)} yield the following three
properties, respectively.
\begin{lemma}\label{lem:c5-color-restrictions}
Fix distinct classes $i,j$ and a clique
$U\subseteq V(G_j)$ in $G_j$. For every $k\notin\{i,j\}$,
the following hold.
\begin{enumerate}[label=\textup{(\roman*)},leftmargin=*]
\item $N_k(a)\cap A_k=\emptyset$ for every $a\in V(G_j)$.
\item There are no distinct $a,a'\in U$ such that
$N_k(a)\cap B_k^-\ne\emptyset$ and
$N_k(a')\cap B_k^+\ne\emptyset$.
\item $E(D_{ki})\cap(R_{ik}^-\times R_{ik}^+)=\emptyset$.
\end{enumerate}
\end{lemma}

\begin{proof}

(i)
Suppose that $x\in N_k(a)\cap A_k$ for some $a\in V(G_j)$,
and choose $c$ with $(x,c)\in P_{ijk}(a)$.
Take five distinct vertices $u_1,u_2,u_3,v,w$, with
$u_1,u_2,u_3$ in class $i$, $v$ in class $j$, and $w$ in class $k$.

If $x$ has an outneighbor, choose arcs $x\to x'$
in $D_{ik}$ and $a'\to a$ in $D_{ij}$, and use the order
$(u_2,u_1,u_3)$ within class $i$.
Otherwise, choose arcs $x'\to x$ in $D_{ik}$ and
$a\to a'$ in $D_{ij}$, and use the order $(u_3,u_1,u_2)$.
These choices are possible because $x\in A_k$ and
$a\in V(G_j)$. In both cases, assign the pair colors according to the following table.
\[
\begin{array}{|c|ccc|c|ccc|ccc|}
\hline
\text{Pair}  & u_1u_2 & u_1u_3 & u_2u_3 & vw
             & u_1v & u_2v & u_3v & u_1w & u_2w & u_3w \\ \hline
\text{Color} & s & s & s & c
             & a & a' & a & x & x & x' \\ \hline
\end{array}
\]
The triple $wu_1v$ is accepted by $(x,c)\in P_{ijk}(a)$.
The triples $u_1vu_2$ and $vu_2u_3$ are accepted by the chosen
arc between $a$ and $a'$, and the triples $u_2u_3w$ and
$u_3wu_1$ are accepted by the chosen arc between $x$ and $x'$.
Thus $(w,u_1,v,u_2,u_3)$ gives a compatible configuration
of type \textup{(I)} with all five cyclic triples accepted
by $\mathcal P$, a contradiction.

(ii)
Suppose that there exist distinct $a,a'\in U$ and colors
$x\in N_k(a)\cap B_k^-$ and
$x'\in N_k(a')\cap B_k^+$.
Choose arcs $y\to x$ and $x'\to y'$ in $D_{ki}$,
and choose $c,c'$ such that $(x,c)\in P_{ijk}(a)$ and
$(x',c')\in P_{ijk}(a')$.

Take five distinct vertices $u_1,u_2,v,w_1,w_2$, with
$u_1,u_2$ in class $i$, $v$ in class $j$, and
$w_1,w_2$ in class $k$.
Use the order $(w_1,w_2)$ within class $k$.
Since $a,a'$ are adjacent in $G_j$, at least one of
$a\to a'$ and $a'\to a$ is an arc of $D_{ij}$.
Use the order $(u_1,u_2)$ within class $i$ if $a\to a'$
is an arc, and $(u_2,u_1)$ otherwise. Assign the pair colors according to the following table.
\[
\begin{array}{|c|cc|cc|ccc|ccc|}
\hline
\text{Pair}  & u_1u_2 & w_1w_2 & u_1v & u_2v
             & u_1w_1 & u_2w_1 & vw_1 & u_1w_2 & u_2w_2 & vw_2 \\ \hline
\text{Color} & s & s & a & a'
             & y & x' & c' & x & y' & c \\ \hline
\end{array}
\]
The triples $w_1w_2u_1$ and $u_2w_1w_2$ are accepted by
the arcs $y\to x$ and $x'\to y'$ of $D_{ki}$,
respectively.
The triples $w_2u_1v$ and $vu_2w_1$ are accepted by
$(x,c)\in P_{ijk}(a)$ and $(x',c')\in P_{ijk}(a')$,
respectively.
Finally, $u_1vu_2$ is accepted by the chosen arc between
$a$ and $a'$.
Thus $(w_1,w_2,u_1,v,u_2)$ gives a compatible configuration
of type \textup{(II)} with all five cyclic triples accepted
by $\mathcal P$, a contradiction.

(iii)
Suppose that there exists an arc  $x\to x'$ of $D_{ki}$ with
$x\in R_{ik}^-$ and $x'\in R_{ik}^+$.
Choose arcs $y\to x$ and $x'\to y'$ in $D_{ik}$.

Take five distinct vertices $u_1,u_2,u_3,w_1,w_2$, with
$u_1,u_2,u_3$ in class $i$, in the order $(u_1,u_2,u_3)$,
and $w_1,w_2$ in class $k$, in the order $(w_1,w_2)$.
Assign the pair colors according to the following table.
\[
\begin{array}{|c|ccc|c|ccc|ccc|}
\hline
\text{Pair}  & u_1u_2 & u_1u_3 & u_2u_3 & w_1w_2
             & u_1w_1 & u_2w_1 & u_3w_1 & u_1w_2 & u_2w_2 & u_3w_2 \\ \hline
\text{Color} & s & s & s & s
             & y & x & x & x' & x' & y' \\ \hline
\end{array}
\]
The triples $u_1w_1u_2$ and $u_3u_1w_1$ are accepted by
$y\to x$, and the triples $u_2w_2u_3$ and $w_2u_3u_1$
are accepted by $x'\to y'$.
The remaining triple $w_1u_2w_2$ is accepted by
$x\to x'$ in $D_{ki}$.
Thus $(u_1,w_1,u_2,w_2,u_3)$ gives a compatible configuration
of type \textup{(III)} with all five cyclic triples accepted
by $\mathcal P$, a contradiction.
\end{proof}

\subsection{Proof of Theorem~\ref{thm:main-c5}}
Fix any $s\in[M]$, and choose $i$ satisfying (\ref{eq:second-arc-bound}).
For $k\ne i$, put $x_k=|R_{ik}^+|/M$, $y_k=|R_{ik}^-|/M$, $z_k=|V(G_k)|/M$ and $a_k=|A_k|/M=x_k+y_k-z_k$. Let $r=\max_{k\ne i}\omega(G_k)$, with the convention that
$\omega(G)=0$ if $V(G)=\emptyset$.
If $r=0$, then $z_k=0$ for every $k\ne i$, and hence
$p_{ik}\le x_ky_k\le (x_k+y_k)^2/4=a_k^2/4\le1/4$,
contradicting \eqref{eq:first-arc-bound}.
Thus $r\ge1$. By Tur\'an's theorem, we have 
$
2|E(G_k)|\le(1-1/r)|V(G_k)|^2$, and hence $p_{ik}\le x_ky_k-z_k^2+2|E(G_k)|/M^2
\le x_ky_k-z_k^2/r.$

Choose $j\ne i$ and a clique $U\subseteq V(G_j)$ of size $r$.
For each $k\notin\{i,j\}$, put
$\overline c_k=r^{-1}\sum_{a\in U}c_k(a)$.
By Lemma~\ref{lem:palette-extraction}\textup{(i)} and
Corollary~\ref{lem:arc-density-bounds}, we have
\begin{equation}\label{eq:c5-three-lower-bounds}
\frac 1m\sum_{k\notin\{i,j\}}\overline c_k\ge D>1/3,\qquad \frac 1m\sum_{k\ne i}p_{ik}\ge D>1/3,\qquad \frac 1m\sum_{k\ne i}p_{ki}\ge D>1/3.
\end{equation}

Fix $k\notin\{i,j\}$, and let $\beta_k=\min\{|B_k^-|,|B_k^+|\}/M$.
By Lemma~\ref{lem:c5-color-restrictions}\textup{(i)},
we have $c_k(a)\le|N_k(a)|/M\le1-a_k$ for every $a\in U$.
If there exists $a_0\in U$ such that
$N_k(a_0)\cap B_k^-\ne\emptyset$, then by
Lemma~\ref{lem:c5-color-restrictions}\textup{(ii)}, we have $N_k(a)\cap B_k^+=\emptyset$ for every $a\in U\setminus\{a_0\}$.
Otherwise, $N_k(a)\cap B_k^-=\emptyset$ for every $a\in U$.
Then, at least $r-1$ colors $a\in U$ satisfy
$c_k(a)\le1-a_k-\beta_k$ and hence $\overline c_k\le1-a_k-\left(1-1/r\right)\beta_k$.

By Lemma~\ref{lem:c5-color-restrictions}\textup{(iii)}, no arc of
$D_{ki}$ lies in $R_{ik}^-\times R_{ik}^+$.
Therefore, we have
\[
p_{ki}\le (|A_k|+|B_k^+|)(|A_k|+|B_k^-|)/M^2-x_ky_k\le a_k-x_ky_k+\beta_k.
\]

Combining the bounds on $p_{ik}$ and $p_{ki}$, we obtain
\[
(1+1/r)p_{ik}+(1-1/r)p_{ki}
\le (1-1/r)(a_k+\beta_k)
+\frac 1r(2x_ky_k-(1+1/r)z_k^2)
\le a_k+(1-1/r)\beta_k,
\]
where the last inequality follows from
$2x_ky_k-z_k^2\le a_k^2\le a_k$.
Together with the bound on $\overline c_k$, this gives $\overline c_k+\left(1+1/r\right)p_{ik}+\left(1-1/r\right)p_{ki}\le1$.

Summing over $k\notin\{i,j\}$ and dividing by $m$,
we obtain
\[
\frac 1m\sum_{k\notin\{i,j\}}\left(\overline c_k+\left(1+1/r\right)p_{ik}+\left(1-1/r\right)p_{ki}\right)\le(m-2)/m.
\]
Since $p_{ij}\le1$ and $p_{ji}\le1$, the bounds in \eqref{eq:c5-three-lower-bounds} give $3D\le{(m-2)/m}+2/m=\nobreak1$,
a contradiction.

Thus $\gamma(C_5)\le1/3$. Together with the lower bound,
we have $\gamma(C_5)=1/3$.
Finally, since $1/3\le\gamma(C_8)\le\gamma(C_5)$, we have
$\gamma(C_8)=1/3$.


\section{Codegree Tur\'an density of $C_7$}\label{sec:C7}

Suppose for a contradiction that $\gamma(C_7)>1/3$.
Choose $1/3<d<\gamma(C_7)$ and $0<\delta<d-1/3$ such that $D=d-\delta>1/3$.
By Proposition~\ref{prop:cycle-kernels}, there is a
$C_7$-free $\{0,1\}$-valued Borel $3$-hypergraphon $W$
with $q_W\ge d$ almost everywhere. Fix an integer $M>4/\delta$ and a sufficiently large
integer $m$, and take a palette $\mathcal P$ supplied by
Lemma~\ref{lem:palette-extraction}.

\subsection{Forbidden configurations}
Since $t(C_7,W)=0$, Lemma~\ref{lem:palette-extraction}\textup{(iii)}
implies that every compatible configuration of $C_7$ has at least
one edge rejected by $\mathcal P$.
We use the following three types of compatible configurations.
In each case, $u_1,\ldots,u_7$ are distinct vertices listed in
cyclic order. We specify each class order by listing the vertices
from first to last.
Note that all class indices refer to pairwise distinct classes,
except that $k=k'$ is allowed in \textup{(III)}.
\begin{enumerate}[label=\textup{(\Roman*)},leftmargin=*,itemsep=3pt]
\item The class sequence is $(i,i,j,i,i,j,k)$, and the orders
within classes $i$ and $j$ are $(u_4,u_1,u_2,u_5)$ and $(u_3,u_6)$,
respectively. A compatible total order is
$u_4\prec u_1\prec u_2\prec u_3\prec u_5\prec u_6\prec u_7$.

\item The class sequence is $(i,i,k,i,i,k,k)$, and the orders
within classes $i$ and $k$ are $(u_4,u_1,u_2,u_5)$ and $(u_6,u_3,u_7)$,
respectively. A compatible total order is
$u_4\prec u_6\prec u_1\prec u_2\prec u_3\prec u_5\prec u_7$.

\item The class sequence is $(j,j,k,i,j,i,k')$.
The orders within classes $i$ and $j$ are $(u_4,u_6)$
and $(u_2,u_1,u_5)$, respectively.
If $k=k'$, use the order $(u_3,u_7)$ within that class.
A compatible total order is
$u_4\prec u_6\prec u_2\prec u_1\prec u_5\prec u_3\prec u_7$.
\end{enumerate}
In each specified total order, the first vertex of any edge meeting
two classes belongs to its repeated class. Thus, for every assignment
of pair colors, at least one of the seven cyclic triples is rejected.

Fix a color $s\in[M]$.
For $\sigma\in\{+,-\}$, let $-\sigma$ denote the opposite sign, and put $R_{ij}^{\sigma}=\{c\in[M]:d_{ij}^\sigma(c)>0\}$.
Define $S_{ij}^{\sigma}=\{a\in[M]:P_{ijk}(a)\cap([M]\times R_{jk}^{\sigma})\ne\emptyset\allowbreak\text{ for some }k\notin\{i,j\}\}$.
For distinct classes $i,j$ and $a\in[M]$, put $c_{ijk}(a)=|P_{ijk}(a)|/M^2$ for every $k\notin\{i,j\}$.
Configurations \textup{(I)}--\textup{(III)} yield the following three
properties, respectively.

\begin{lemma}\label{lem:c7-color-restrictions}
The following conditions hold.
\begin{enumerate}[label=\textup{(\roman*)},leftmargin=*]
\item For distinct classes $i,j,k$ and $\sigma\in\{+,-\}$, we have $P_{ijk}(a)\cap(R_{ik}^{-\sigma}\times[M])=\emptyset$ for every $a\in R_{ij}^{\sigma}$.
\item For distinct classes $i,k$, we have
$E(D_{ki})\cap(R_{ik}^-\times R_{ik}^+)=\emptyset$.
\item For distinct classes $i,j$, we have $E(D_{ij})\cap(S_{ij}^+\times S_{ij}^-)=\emptyset$.
\end{enumerate}
\end{lemma}

\begin{proof}
The colors of the unspecified pairs, including the entries marked $*$, can be arbitrarily chosen.

(i)
Suppose that $(x,c)\in P_{ijk}(a)$ for some
$a\in R_{ij}^{\sigma}$ and $x\in R_{ik}^{-\sigma}$.
Interchanging $j$ and $k$ and their corresponding colors if
necessary, assume that $\sigma=-$.
Choose arcs $a'\to a$ in $D_{ij}$ and $x\to x'$ in $D_{ik}$.

Take $u_1,\ldots,u_7$ with the classes and class orders in
\textup{(I)}. Assign the pair colors according to the following table.
\[
\begin{array}{c|ccccccc}
    & u_1 & u_2 & u_3 & u_4 & u_5 & u_6 & u_7 \\ \hline
u_1 & -   & s   & a'  & s   & s   & a   & x   \\
u_2 & s   & -   & a   & s   & s   & *   & x'  \\
u_3 & a'  & a   & -   & a'  & a   & *   & *   \\
u_4 & s   & s   & a'  & -   & s   & a'  & *   \\
u_5 & s   & s   & a   & s   & -   & a   & x   \\
u_6 & a   & *   & *   & a'  & a   & -   & c   \\
u_7 & x   & x'  & *   & *   & x   & c   & -
\end{array}
\]
The triples $u_1u_2u_3,u_2u_3u_4,u_3u_4u_5,u_4u_5u_6$
are accepted by $a'\to a$ in $D_{ij}$.
The triples $u_5u_6u_7$ and $u_6u_7u_1$ are accepted by
$(x,c)\in P_{ijk}(a)$, and $u_7u_1u_2$ is accepted by
$x\to x'$ in $D_{ik}$.
Thus $(u_1,\ldots,u_7)$ gives a compatible configuration
of type \textup{(I)} with all seven cyclic triples accepted
by $\mathcal P$, a contradiction.

(ii)
Suppose that $x\to x'$ is an arc of $D_{ki}$ with
$x\in R_{ik}^-$ and $x'\in R_{ik}^+$.
Choose arcs $y\to x$ and $x'\to y'$ in $D_{ik}$.

Take $u_1,\ldots,u_7$ with the classes and class orders in \textup{(II)}. Assign the pair colors according to the following table.
\[
\begin{array}{c|ccccccc}
    & u_1 & u_2 & u_3 & u_4 & u_5 & u_6 & u_7 \\ \hline
u_1 & -   & s   & y   & s   & s   & x   & x'  \\
u_2 & s   & -   & x   & s   & s   & *   & y'  \\
u_3 & y   & x   & -   & y   & x   & s   & s   \\
u_4 & s   & s   & y   & -   & s   & y   & *   \\
u_5 & s   & s   & x   & s   & -   & x   & x'  \\
u_6 & x   & *   & s   & y   & x   & -   & s   \\
u_7 & x'  & y'  & s   & *   & x'  & s   & -
\end{array}
\]
The triples $u_1u_2u_3,u_2u_3u_4,u_3u_4u_5,u_4u_5u_6$
are accepted by $y\to x$ in $D_{ik}$.
The triples $u_5u_6u_7$ and $u_6u_7u_1$ are accepted by
$x\to x'$ in $D_{ki}$, and $u_7u_1u_2$ is accepted by
$x'\to y'$ in $D_{ik}$.
Thus $(u_1,\ldots,u_7)$ gives a compatible configuration
of type \textup{(II)} with all seven cyclic triples accepted
by $\mathcal P$, a contradiction.

(iii)
Suppose that $a_+\to a_-$ is an arc of $D_{ij}$ with
$a_+\in S_{ij}^+$ and $a_-\in S_{ij}^-$.
Choose classes $k,k'\notin\{i,j\}$ and colors
$x_+,x_-,c_+,c_-\in[M]$ such that $(x_+,c_+)\in P_{ijk}(a_+)$, $(x_-,c_-)\in P_{ijk'}(a_-)$, $c_+\in R_{jk}^+$, $c_-\in R_{jk'}^-$.
Choose arcs $c_+\to c'_+$ in $D_{jk}$ and
$c'_-\to c_-$ in $D_{jk'}$.

Take $u_1,\ldots,u_7$ with the classes and class orders in
\textup{(III)}. Assign the pair colors according to the following table.
\[
\begin{array}{c|ccccccc}
    & u_1  & u_2  & u_3  & u_4 & u_5 & u_6 & u_7  \\ \hline
u_1 & -    & s    & c'_+ & *   & s   & a_- & c_-  \\
u_2 & s    & -    & c_+  & a_+ & s   & *   & c'_- \\
u_3 & c'_+ & c_+  & -    & x_+ & c_+ & *   & *    \\
u_4 & *    & a_+  & x_+  & -   & a_+ & s   & *    \\
u_5 & s    & s    & c_+  & a_+ & -   & a_- & c_-  \\
u_6 & a_-  & *    & *    & s   & a_- & -   & x_-  \\
u_7 & c_-  & c'_- & *    & *   & c_- & x_- & -
\end{array}
\]
The triples $u_1u_2u_3$ and $u_7u_1u_2$ are accepted by
$c_+\to c'_+$ in $D_{jk}$ and $c'_-\to c_-$ in $D_{jk'}$,
respectively.
The triples $u_2u_3u_4,u_3u_4u_5$ are accepted by
$(x_+,c_+)\in P_{ijk}(a_+)$, and $u_5u_6u_7,u_6u_7u_1$
are accepted by ${(x_-,c_-)\in P_{ijk'}(a_-)}$.
Finally, $u_4u_5u_6$ is accepted by $a_+\to a_-$ in $D_{ij}$.
This also works when $k=k'$, since no cyclic triple contains
both $u_3$ and $u_7$.
Thus $(u_1,\ldots,u_7)$ gives a compatible configuration
of type \textup{(III)} with all seven cyclic triples accepted
by $\mathcal P$, a contradiction.
\end{proof}

\subsection{Proof of Theorem~\ref{thm:main-c7}}
By Lemma~\ref{lem:palette-extraction}\textup{(i)} and
Corollary~\ref{lem:arc-density-bounds}, we have
\begin{equation}\label{eq:c7-lower-bounds}
\frac 1m\sum_{k\notin\{i,j\}} c_{ijk}(a)\ge D>1/3,\qquad \frac 1m\sum_{k\ne i} p_{ik}\ge D>1/3.
\end{equation}
The first inequality holds for every $i\ne j$ and $a\in[M]$,
and the second for every $i\in[m]$.

For each ordered pair $(i,j)$ with $i\ne j$ and $p_{ij}>0$, choose an arc
$a\to a'$ of $D_{ij}$.
By Lemma~\ref{lem:c7-color-restrictions}\textup{(iii)},
either $a\notin S_{ij}^+$ or $a'\notin S_{ij}^-$.
Since $a\in R_{ij}^+$ and $a'\in R_{ij}^-$, we can choose
a color $a_{ij}$ and a sign $\sigma\in\{+,-\}$ such that $a_{ij}\in R_{ij}^{\sigma}\setminus S_{ij}^{\sigma}$. Fix such a pair $(i,j)$ and its sign $\sigma$, and let
$k\notin\{i,j\}$. If $(r,t)\in P_{ijk}(a_{ij})$, then
Lemma~\ref{lem:c7-color-restrictions}\textup{(i)} and the fact that
$a_{ij}\notin S_{ij}^{\sigma}$ imply that
$d_{ik}^{-\sigma}(r)=d_{jk}^\sigma(t)=0$.
Applying Lemma~\ref{lem:c7-color-restrictions}\textup{(i)} to the classes
$k,i,j$ also gives $d_{ki}^\sigma(r)d_{kj}^{-\sigma}(t)=0$.

By Lemma~\ref{lem:c7-color-restrictions}\textup{(ii)}, if $x\to y$
is an arc of $D_{ki}$, then $y\to x$ is not an arc of $D_{ik}$.
Hence, for every $r,t\in[M]$, we have
$d_{ik}^{-\sigma}(r)+d_{ki}^\sigma(r)\le M$ and
$d_{jk}^\sigma(t)+d_{kj}^{-\sigma}(t)\le M$, which imply
\[
(M-d_{ik}^{-\sigma}(r))(M-d_{jk}^\sigma(t))
-d_{ki}^\sigma(r)d_{kj}^{-\sigma}(t)\ge0.
\]
Therefore, for every $r,t\in[M]$, we have
\[
M^2\mathbf 1_{\{(r,t)\in P_{ijk}(a_{ij})\}}
\le (M-d_{ik}^{-\sigma}(r))(M-d_{jk}^\sigma(t))
-d_{ki}^\sigma(r)d_{kj}^{-\sigma}(t),
\]
where equality holds whenever $(r,t)\in P_{ijk}(a_{ij})$.

Summing over $r,t\in[M]$ and dividing by $M^4$, we obtain $c_{ijk}(a_{ij})\le (1-p_{ik})(1-p_{jk})-p_{ki}p_{kj}$.

Moreover, by cyclically relabelling $(i,j,k)$ as $(k,i,j)$,
we have
$
\sum_{i\ne j}\sum_{k\notin\{i,j\}}p_{ij}p_{ik}p_{jk}
=\sum_{i\ne j}\sum_{k\notin\{i,j\}}p_{ij}p_{ki}p_{kj}.
$
Summing the bound on $c_{ijk}(a_{ij})$ over $k\notin\{i,j\}$,
multiplying by $p_{ij}/m$, and then summing over all ordered pairs
$(i,j)$ with $i\ne j$ and $p_{ij}>0$, we obtain
\[
\begin{aligned}
D\sum_{i\ne j}p_{ij}&\le \frac 1m\sum_{i\ne j}\sum_{k\notin\{i,j\}}p_{ij}\bigl((1-p_{ik})(1-p_{jk})-p_{ki}p_{kj}\bigr)\\
&=\frac 1m\sum_{i\ne j}p_{ij}\Bigl(m-2-\sum_{k\notin\{i,j\}}(p_{ik}+p_{jk})\Bigr)\\
&\le (1-2D)\sum_{i\ne j}p_{ij},
\end{aligned}
\]
where the first and last inequalities follow from
\eqref{eq:c7-lower-bounds}.
Since $\sum_{i\ne j}p_{ij}\ge m^2D>0$, we have $3D\le1$,
contrary to $D>1/3$.
Thus $\gamma(C_7)\le1/3$. Together with the lower bound, this gives $\gamma(C_7)=1/3$.

\bigskip
\noindent{\bf \large Declaration on the use of AI} \\
The authors developed this work with the help of ChatGPT 6.1 Pro. The authors digested, rewrote and checked the proofs and take full responsibilities of the correctness of the manuscript.
ChatGPT 6.1 was also used for polishing the writing. 

\bibliographystyle{abbrv}
\bibliography{refs}
\end{document}